\documentclass[12pt]{amsart}
\usepackage[T1]{fontenc}
\usepackage{lmodern,microtype}
\usepackage[a4paper,margin=31mm]{geometry}
\usepackage{mathtools,amssymb,xcolor}
\usepackage{hyperref}
\hypersetup{colorlinks=true,linkcolor=blue!45!black,citecolor=blue!45!black,
  urlcolor=blue!55!black,
  pdftitle={Rigidity of Compact Weakly Bochner-Flat Kahler Metrics},
  pdfauthor={Xingluan Wang}}
\numberwithin{equation}{section}
\theoremstyle{plain}
\newtheorem{theorem}{Theorem}[section]
\newtheorem{lemma}[theorem]{Lemma}

\newtheorem{corollary}[theorem]{Corollary}
\theoremstyle{definition}
\newtheorem{definition}[theorem]{Definition}
\theoremstyle{remark}

\DeclareMathOperator{\Scal}{Scal}
\DeclareMathOperator{\tr}{tr}

\newcommand{\rh}{\widetilde\rho}
\newcommand{\pc}{p_{\mathrm c}}
\newcommand{\pnc}{p_{\mathrm{nc}}}

\newcommand{\CP}{\mathbb{CP}}

\newcommand{\FS}{\mathrm{FS}}

\title[Rigidity of compact WBF K\"ahler metrics]{Rigidity of Compact Weakly Bochner-Flat K\"ahler Metrics}
\author{Xingluan Wang}
\date{}

\begin{document}
\begin{abstract}
Let $M$ be a compact weakly Bochner-flat K\"ahler manifold. We prove that if $M$ admits a Hamiltonian two-form of order at least two, then $M$ is holomorphically isometric to complex projective space with a Fubini--Study metric up to scale.
As a consequence, every compact weakly Bochner-flat K\"ahler manifold has order at most one, confirming a conjecture of Apostolov, Calderbank, Gauduchon, and T{\o}nnesen-Friedman.
\end{abstract}
\maketitle

\section{Introduction}
A K\"ahler manifold $(M,g,J,\omega)$ of complex dimension $m$ is said to be weakly Bochner-flat (WBF) if its Bochner tensor $W^{\mathcal K}$ is coclosed, i.e., $\delta  W^{\mathcal K}=0$.
Apostolov et al.~\cite[equation~(1.1)]{ACGTF-IV} summarized the relations among several classes of special K\"ahler metrics in the following diagram:
\begin{equation*}
\begin{array}{ccccc}
\text{CHSC} & \Longrightarrow & \text{K\"ahler--Einstein} & \Longrightarrow & \text{CSC} \\
\Downarrow & & \Downarrow & & \Downarrow \\
\text{Bochner-flat} & \Longrightarrow & \text{WBF} & \Longrightarrow & \text{Extremal}.
\end{array}
\end{equation*}
Here CHSC and CSC stand for constant holomorphic sectional curvature and constant scalar curvature, respectively.
WBF metrics thus provide a natural generalization of both K\"ahler--Einstein and Bochner-flat metrics.
The rigidity of K\"ahler metrics with harmonic Bochner tensor has also been studied under additional geometric assumptions.
Kim~\cite{Kim2009} proved that an irreducible WBF K\"ahler manifold with constant scalar curvature is K\"ahler--Einstein, and obtained the same conclusion in the compact case under the assumption of nonpositive Ricci curvature.
Chen and Zhu~\cite{ChenZhu2012} established rigidity and splitting results for complete gradient K\"ahler--Ricci solitons with harmonic Bochner tensor.
More recently, Petersen and Wink~\cite[Theorem~B]{PetersenWink2022} proved that a compact WBF K\"ahler manifold with $\lfloor(m+1)/2\rfloor$-nonnegative K\"ahler curvature operator is locally symmetric.

The study of WBF K\"ahler metrics is closely related to the theory of Hamiltonian two-forms.
We recall the definition of a Hamiltonian two-form and its order \cite{ACG-I}.
\begin{definition}
A real $J$-invariant two-form $\phi$ on a K\"ahler manifold $(M,g,J,\omega)$ is Hamiltonian if
\[
2\nabla_X\phi
=d\tr_\omega\phi\wedge(JX)^\flat
-(Jd\tr_\omega\phi)\wedge X^\flat
\]
for every vector field $X$.
The order of $\phi$, denoted by $\ell(\phi)$, is the number of its nonconstant eigenvalues with respect to $\omega$.
\end{definition}

Apostolov et al.~\cite[Proposition~1]{ACG-I} showed that a K\"ahler metric $g$ is WBF if and only if its normalized Ricci form
$
\rh=\rho-\frac{\Scal_g}{2(m+1)}\omega
$
is Hamiltonian.
The order of a WBF metric is defined to be the order of $\rh$.
They classified compact WBF K\"ahler manifolds of order zero or one.
A WBF Kähler manifold \(M\) of order zero is generalized Kähler–Einstein (i.e., its universal cover is a product of Kähler–Einstein manifolds).
In the order-one case,
$
    M=\mathbb P(E_0\oplus E_\infty)\to S
$ under suitable assumption. Here $S$ is generalized Kähler–Einstein and $E_0$ and $E_\infty$ are projectively flat Hermitian holomorphic vector bundles.

While WBF K\"ahler metrics of order one have been extensively studied, much less is known about the existence of higher-order metrics. In the absence of blow-downs, Apostolov et al.~\cite[Remark~13]{ACGTF-II} obtained, by a parameter count, the expected dimension
$
    N(1-\ell)
$
for the corresponding family of WBF K\"ahler metrics over a product of $N$ compact Hodge K\"ahler manifolds.
The classification of compact WBF K\"ahler manifolds in complex dimensions two and three was established in \cite{ACG2003,ACGTF-IV}.
In both cases, the order of the normalized Ricci form is at most one.

The above observations led to the conjecture that every compact WBF K\"ahler metric has order at most one \cite[Remark~5.1]{ACGTF-IV}.
In this paper, we prove the following stronger rigidity theorem.

\begin{theorem}\label{main1}
Let $(M,g,J,\omega)$ be a compact connected WBF K\"ahler manifold of complex dimension $m$.
If $M$ admits a Hamiltonian two-form of order at least two, then $(M,g,J)$ is holomorphically isometric to $(\CP^m,cg_{\FS})$ for some $c>0$.
\end{theorem}

The conjecture follows immediately from Theorem~\ref{main1}. Indeed, the Fubini–Study metric on \(\mathbb{CP}^m\) has order zero as a WBF metric, but admits Hamiltonian two-forms of every order between 0 and \(m\). Our main result shows that this is the only compact WBF Kähler manifold which admits a Hamiltonian two-form of order at least two.

\begin{corollary}\label{order1}
Every compact connected WBF K\"ahler manifold has order at most one, i.e., $\ell(\rh)\leq1$.
\end{corollary}

The smoothness assumption is essential: compact Bochner-flat orbifolds with normalized Ricci forms of higher order exist on weighted projective spaces \cite[Section~3.3.2]{ACGTF-II}.

\section{Preliminaries on Hamiltonian two-forms}
We recall some basic facts in \cite{ACG-I,ACGTF-II}.
Let $(M, g, J,\omega)$ be a compact K\"ahler manifold with a hamiltonian two-form $\phi$.
We define the momentum polynomial of $\phi$ to be $p(t)=(-1)^m\operatorname{pf}(\phi-t\omega)$.
Write
\[
    p(t)=\pc(t)\pnc(t),\qquad
    \pnc(t)=\prod_{j=1}^{\ell}(t-\xi_j),\qquad
    \pc(t)=\prod_{\xi}(t-\xi)^{m_\xi},
\]
where $\xi_1,\ldots,\xi_\ell$ are the nonconstant roots of $p$ and the product over $\xi$ is taken over the distinct constant roots of $p$, with $m_\xi$ denoting the multiplicity of the root $\xi$.

By the classification theorems, there exist a dense open subset $M^0\subset M$, constants $\beta_0<\cdots<\beta_\ell$ and functions $F_1,\ldots,F_\ell$ of one variable such that the following properties hold.
\begin{enumerate}
    \item The polynomial $\pc$ factors as
    \begin{equation}\label{eq:factorization}
        \pc(t)=\prod_{i=0}^{\ell}(t-\beta_i)^{d_i}
        \prod_{a\in A}(t-\eta_a)^{d_a},
    \end{equation}
    where $d_i\geq0$ and $d_a>0$ are integers, $A$ is a finite index set, and $\eta_a\notin[\beta_0,\beta_\ell]$ for every $a\in A$.
    \item On $M^0$, the K\"ahler metric can be written as (see \cite[Theorem~1]{ACG-I} for the notation)
    \begin{equation}\label{eq:metric}
        g=\sum_{\xi}\pnc(\xi)g_{\xi}
        +\sum_{j=1}^{\ell}\frac{p'(\xi_j)}{F_j(\xi_j)}d\xi_j^2
        +\sum_{j=1}^{\ell}\frac{F_j(\xi_j)}{p'(\xi_j)}
        \left(\sum_{r=1}^{\ell}\sigma_{r-1}(\hat{\xi}_j)\theta_r\right)^2,
    \end{equation}
\end{enumerate}

\section{Proof of the main results}
Let $\mathcal H(g)$ be the real vector space of Hamiltonian two-forms on $M$. Then we have the following lemma.
\begin{lemma}\label{lem:mobility}
Let $(M,g,J,\omega)$ be a compact connected K\"ahler manifold of complex dimension $m$. If $M$ admits a Hamiltonian two-form $\phi$ of order $\ell\geq1$,
then one of the following holds:
\begin{itemize}
    \item[(i)] $(M,g,J)$ is holomorphically isometric to $(\mathbb{CP}^m,cg_{\mathrm{FS}})$ for some constant $c>0$;
    \item[(ii)] $\mathcal H(g)=\operatorname{span}_{\mathbb R}\{\omega,\phi\}$.
\end{itemize}
\end{lemma}

\begin{proof}
By \cite[Remark~9]{CMR}, either $M$ is a quotient of a Fubini--Study projective space or $\dim_{\mathbb R}\mathcal H(g)=2$.
In the former case, since $M$ is smooth and every holomorphic isometry of $\mathbb{CP}^m$ has a fixed point, the quotient is trivial.
In the latter case, since $\omega$ is parallel and $\phi$ is not parallel, they are linearly independent. Hence
$
    \mathcal H(g)=\operatorname{span}_{\mathbb R}\{\omega,\phi\}.
$
\end{proof}

To prove Theorem~\ref{main1}, it suffices to show that case~(ii) of Lemma~\ref{lem:mobility} implies case~(i) under the assumptions of the theorem.
\begin{proof}[Proof of Theorem~\ref{main1}]

We assume $\mathcal H(g)=\operatorname{span}_{\mathbb R}\{\omega,\phi\}$. Then the normalized Ricci form $\rh$ has the form
\[
\rh=a \omega +b \phi,\qquad a,b \in \mathbb R.
\]
By \cite{ACGTF-II}, there exist a smooth function $\Theta(t)$ and a polynomial
$
    Q(t)=\sum_{r=-1}^{\ell}b_rt^{\ell-r}
$ on $[\beta_0,\beta_\ell]$ such that
\begin{equation}\label{eq1}
    F_j(t)=\pc(t)\Theta(t),\qquad F_j'(t)=\pc(t)Q(t) ,\qquad t\in(\beta_{j-1},\beta_j),\quad j=1,\ldots,\ell,
\end{equation}
with
\begin{equation}\label{eq:boundary}
    \Theta(\beta_i)=0,\qquad
    \Theta'(\beta_i)=-cR'(\beta_i),
    \qquad i=0,\ldots,\ell, \quad c>0,
\end{equation}
where
    \[
        R(t)=\prod_{i=0}^{\ell}(t-\beta_i).
    \]
Taking the one-sided limit in
\[
    Q(t)=\Theta'(t)+\frac{\pc'(t)}{\pc(t)}\Theta(t)
\]
and using \eqref{eq:factorization} and \eqref{eq:boundary}, we obtain
\[
    Q(\beta_i)=(d_i+1)\Theta'(\beta_i)
    =-c(d_i+1)R'(\beta_i),
    \qquad i=0,\ldots,\ell.
\]
Since $\deg R=\ell+1$ and $\deg Q\leq \ell+1$, we have
\[
    \frac{Q(t)}{R(t)}
    =b_{-1}-c\sum_{i=0}^{\ell}\frac{d_i+1}{t-\beta_i}.
\]
On the other hand, by \eqref{eq:factorization},
\[
    \frac{\pc'(t)}{\pc(t)}
    =\sum_{i=0}^{\ell}\frac{d_i}{t-\beta_i}
    +\sum_{a\in A}\frac{d_a}{t-\eta_a}.
\]
Let $G(t)=\pc(t)(\Theta(t)+cR(t))$.
Using \eqref{eq1} and $R'/R=\sum_{i=0}^{\ell}(t-\beta_i)^{-1}$, we obtain
\begin{align*}
    G'(t)
    &=\pc Q+c\pc'R+c\pc R'\\
    &=\pc R\left(\frac{Q}{R}
    +c\frac{\pc'}{\pc}+c\frac{R'}{R}\right)\\
    &=\pc R\left(b_{-1}+c\sum_{a\in A}
    \frac{d_a}{t-\eta_a}\right).
\end{align*}
Note that $G(\beta_i)=0$ for $i=0,\ldots,\ell$.
By Rolle's theorem, for every $j=1,\ldots,\ell$ there exists $t_j\in(\beta_{j-1},\beta_j)$ such that $G'(t_j)=0$.
Since $p_c(t_j)R(t_j)\neq0$ for every $j$, the function
\[
    H(t)=b_{-1}+c\sum_{a\in A}\frac{d_a}{t-\eta_a}
\]
has at least $\ell$ distinct zeros in $(\beta_0,\beta_\ell)$.
If $A\neq\varnothing$, then
\[
    H'(t)=-c\sum_{a\in A}\frac{d_a}{(t-\eta_a)^2}<0
\]
on $[\beta_0,\beta_\ell]$, which contradicts the existence of at least two distinct zeros of $H$.
Hence $A=\varnothing$, and consequently $H\equiv b_{-1}=0$.
It follows that $G\equiv0$. Since $\pc$ does not vanish on each $(\beta_{j-1},\beta_j)$, we obtain
\begin{equation}\label{eq:rigid-profile}
    \Theta(t)=-cR(t)=-c\prod_{i=0}^{\ell}(t-\beta_i),
    \qquad t\in[\beta_0,\beta_\ell].
\end{equation}
Thus $\deg \Theta=\ell +1$ and $\Theta(\beta_j)=0$  for all $j$.
It follows from \cite[Theorems~3 and~4]{CMR} that
$(M,g,J)$ is an orbifold quotient of a Fubini--Study projective space.
As in the proof of Lemma~\ref{lem:mobility}, the quotient must be trivial.
This completes the proof.
\end{proof}

\begin{proof}[Proof of Corollary~\ref{order1}]
Suppose that $\ell(\widetilde{\rho})\geq2$.
By Theorem~\ref{main1}, $g$ is a Fubini--Study metric up to scaling.
In particular, $\widetilde{\rho}$ is parallel and hence has order zero, a contradiction.
\end{proof}

\end{document}